\documentclass[11pt,a4paper]{article}

\usepackage[T1]{fontenc}
\usepackage[utf8]{inputenc}
\usepackage{lmodern}
\usepackage[margin=27mm]{geometry}
\usepackage{amsmath,amssymb,amsthm,mathtools}
\usepackage{microtype}
\usepackage{enumitem}
\usepackage{fancyhdr}
\usepackage{xcolor}
\usepackage{todonotes}
\usepackage[colorlinks=true,linkcolor=blue!45!black,citecolor=blue!45!black,urlcolor=blue!45!black]{hyperref}

\hypersetup{
  pdftitle={New Godbersen-type inequalities and their relatives},
  pdfsubject={Mixed volumes, diagonal embeddings, and Rogers-Shephard inequalities},
  pdfkeywords={mixed volumes, Rogers-Shephard inequality, Godbersen inequality, convex bodies}
}
\allowdisplaybreaks[2]
\setlist[enumerate]{itemsep=3pt,topsep=5pt}

\newtheorem{theorem}{Theorem}[section]
\newtheorem{lemma}[theorem]{Lemma}
\newtheorem{proposition}[theorem]{Proposition}
\newtheorem{corollary}[theorem]{Corollary}
\theoremstyle{remark}
\newtheorem{remark}[theorem]{Remark}

\newcommand{\R}{\mathbb R}

\newcommand{\vol}{\operatorname{vol}}

\newcommand{\cQ}{\mathcal Q}

\title{\bfseries New Godbersen-type inequalities and their relatives}
\author{Shiri Artstein-Avidan, Arnon Chor, Yaron Ostrover}
\date{\today}

\begin{document}
\maketitle
\thispagestyle{plain}

\begin{abstract}
We prove several sharp mixed-volume inequalities which reduce to Godbersen's inequality when all involved bodies coincide. Among these is a reflected analogue of an inequality of Lehmann and Xiao,
whose original inequality we also strengthen by obtaining a sharp remainder term.
We provide several applications, including a characterization of 
the minimizers of 
two forms of Ruzsa's triangle inequality for convex bodies, as well as several related results of similar flavor. 
\end{abstract}

\section{Introduction and main results}
\label{sec:intro}

Mixed volumes lie at the heart of convex geometry, and their study
continues to be a rich source of questions and ideas, with deep new connections
to various branches of mathematics. They arise naturally as the coefficients in Minkowski's celebrated
polynomial expansion for the volume of a Minkowski sum
(see, e.g.,~\cite[Theorem~5.1.7, p.~280]{Schneider}). Namely, for convex bodies 
$K_1,\ldots,K_m\subset\mathbb{R}^n$ and nonnegative scalars
$t_1,\ldots,t_m$, one has
\[
\vol \left(\sum_{i=1}^m t_iK_i\right)
=\sum_{i_1,\ldots,i_n=1}^m
t_{i_1}\cdots t_{i_n}V(K_{i_1},\ldots,K_{i_n}),
\]
where $V$, called the mixed volume, is the unique
symmetric functional satisfying this identity. Throughout, a convex body is a compact
convex set with nonempty interior. We also use mixed volumes of
nonempty compact convex sets of lower dimension, defined by continuity.

\medskip 
A long-standing conjecture of Godbersen~\cite{Godbersen},
dating back to 1938, concerning the mixed volumes of a convex
body and its reflection was recently resolved by Kotrbat\'y
and Mouamine~\cite{KM} by means of an elegant and surprisingly simple argument. In the course of our own attempts to resolve the conjecture,
we were led to a far-reaching generalization which, at the time,
seemed well beyond reach. As it turns out, a suitable modification
of their argument allows us to establish this stronger result,
bringing together, in a rather unexpected way, several seemingly
unrelated results in the theory of mixed volumes.
This is the subject of the present note.

\medskip 

Our first main result is a three-body inequality. We shall later
provide further generalizations, with equally simple proofs.
However, the following theorem already recovers several important
inequalities as special cases. Here and in what follows, we use
$V(A[j],B[n-j])$ to denote the mixed volume of $j$ copies of $A$
and $n-j$ copies of $B$.

\begin{theorem}\label{thm:three bodies}
Let $n\geq 2$, let $K,L,M\subset\R^n$ be three convex bodies,
and let $1\leq j\leq n-1$. Then
\[
\vol(K) V(L[j],-M[n-j])
\leq \binom{n}{j} V(K[n-j],L[j]) V(K[j],M[n-j]).
\]
\end{theorem}

If any one of the bodies $K,L,M$ is centrally symmetric,
Theorem~\ref{thm:three bodies} follows from a result of Lehmann
and Xiao~\cite[Theorem~5.9]{LX}, which states that
\[
\vol(K) V(L[j],M[n-j])
\leq \binom{n}{j} V(K[n-j],L[j]) V(K[j],M[n-j]).
\]
We mention that although the constant $\binom nj$ in the inequality of Lehmann
and Xiao is sharp, equality is never attained for convex bodies
with nonempty interior. In fact, in Section~\ref{sec:LX-remainder}
we give a sharp lower bound for the deficit in their inequality
in terms of the volumes of the three bodies.
No such improvement is possible in
Theorem~\ref{thm:three bodies}, as is seen by taking
$K=L=M$ to be a simplex. We do not attempt a complete characterization of equality in
Theorem~\ref{thm:three bodies}. 

\medskip 

The seemingly innocuous change of sign, however, makes all the
difference for our purposes. Indeed, taking $K=L=M$ in
Theorem~\ref{thm:three bodies} yields precisely the celebrated
Godbersen conjecture,
\[
V(K[j],-K[n-j])\leq \binom{n}{j}\vol(K).
\]
Taking $K=L$ in Theorem \ref{thm:three bodies} we obtain the following
generalization of Godbersen's inequality.
\begin{corollary}\label{cor:minus-fun}
 Let $n\ge 2$, let $K,M\subset\R^n$ be  convex bodies  and let $1\leq j\leq n-1$. Then 
\[
  V(K[j],-M[n-j])
 \le \binom nj  V(K[j],M[n-j]).
\]
\end{corollary}
\noindent In Section \ref{sec:multilinear}, Corollary \ref{cor:god-multibody}, we obtain the stronger inequality
\[
  V(K_1, \ldots , K_j ,-M[n-j])
 \le \binom nj  V(K_1, \ldots , K_j ,M[n-j]).
\]

In fact, Corollary \ref{cor:minus-fun} has a strengthening, which is intimately connected with Wills's inequality and some of its relatives, and has to do with inclusion. Applying Theorem \ref{thm:three bodies} under  
an assumption $K\subseteq L$, 
and replacing on the right-hand side $V(K[n-j],L[j])$ by  $\vol(L)$, which is at least as large by monotonicity of mixed volumes, one gets the following:

\begin{corollary}\label{cor:inclusion}
 Let $n\ge 2$, let $K,L,M\subset\R^n$ be  convex bodies with $K\subseteq L$, and let $1\leq j\leq n-1$. Then 
\[
 \frac{1}{\vol(L)}V(L[j],-M[n-j])
\leq \binom{n}{j} \frac{1}{\vol(K)}V(K[j],M[n-j]).
\]
\end{corollary}

\medskip 

In addition to the above-mentioned corollaries, a surprisingly rich variety of seemingly
unrelated inequalities follow from Theorem~\ref{thm:three bodies} and its generalization Theorem \ref{thm:two-factor}. 
The paper is organized as follows. In Section \ref{sec:proof of three bodies}
  we prove Theorem~\ref{thm:three bodies}. Section \ref{sec:more-cor} is devoted to several of its applications. 
  These include Wills's inequality and its quermassintegral versions, a strengthened term-by-term Rogers-Shephard inequality, and 
Ruzsa's reflected triangle inequality with an explicit deficit. 
Considering the unreflected Ruzsa inequality 
led us
to conjecture and prove a sharp refinement of the inequality of Lehmann and Xiao.
In Section~\ref{sec:multilinear} we generalize the product space
argument from Section \ref{sec:proof of three bodies} to obtain a multilinear extension of our main theorem, as well as several corollaries and applications. 
We conclude in Section~\ref{sec:conjugate-RS} with a discussion of the
Rogers-Shephard inequality for two bodies and its reverse, the Rogers-Shephard-Spingarn inequality, in both reflected and unreflected forms. We give a 
direct 
proof of a strengthening of a recent inequality of Milman, Nakamura
and Tsuji~\cite[Corollary~1.2]{MNT}, as well as a strengthening of a corresponding upper bound.
  
\medskip

\noindent{{\bf Acknowledgment:} the first and third named authors were supported by the Israel Science Foundation (grant 1626/25 and grant 769/26). The second named author was supported by the ISTA-Fellow postdoctoral program.
}
\medskip

\noindent{{\bf AI statement:} The original conception and main mathematical ideas underlying this work were developed by the authors independently of any AI assistance. ChatGPT and Claude were subsequently used to assist with language editing and the discussion of mathematical arguments. The authors have independently verified all mathematical results and proofs and take full responsibility for the manuscript.}

\section{The product space argument and the proof of Theorem~\ref{thm:three bodies}}
\label{sec:proof of three bodies}

Following the beautiful idea of Kotrbat\'y and Mouamine~\cite{KM},
we shall work in twice the ambient dimension. Throughout this
section we use $V_n$ and $V_{2n}$ to distinguish between mixed
volumes in $\R^n$ and $\R^{2n}$, respectively. Consider the three embeddings $i_1,i_2,\Delta:\R^n\to\R^{2n}$
given by
\[
i_1(x)=(x,0),\qquad i_2(x)=(0,x),\qquad \Delta(x)=(x,x).
\]
The key observation, as in their work, is that, since $\Delta K\subseteq K\times K$,
monotonicity of mixed volumes gives for $0\le j \le n$
\begin{equation}\label{eq:key monotonicity}
 V_{2n}(\Delta K[n],i_1L[j],i_2M[n-j])
 \leq V_{2n}((K\times K)[n],i_1L[j],i_2M[n-j]).
\end{equation}
All that remains is to identify the two sides of this inequality.
For this purpose, we shall use two well-known properties of mixed volumes. The
first is their invariance under volume-preserving linear
transformations. The second is the following projection formula, see \cite[Theorem 5.3.1]{Schneider}.
Let $K_1,\ldots,K_n\subset\R^n$ and
$K_{n+1},\ldots,K_{2n}\subset\R^{2n}$ be convex bodies, and let
$P_1:\R^{2n}\to\R^n$ be given by $P_1(x,y)=x$. Then
\begin{equation}\label{eq:projection formula}
 \binom{2n}{n}
V_{2n}(i_2K_1,\ldots,i_2K_n,K_{n+1},\ldots,K_{2n}) =V_n(K_1,\ldots,K_n)
V_n(P_1K_{n+1},\ldots,P_1K_{2n}).
\end{equation}

\begin{lemma}\label{lem:diagonal}
Let $K\subset\R^n$ and $K_1,\ldots,K_n\subset\R^{2n}$ be
convex bodies, and let $T:\R^{2n}\to\R^n$ be given by
$T(x,y)=x-y$. Then
\[
\binom{2n}{n}V_{2n}(\Delta K[n],K_1,\ldots,K_n)
=\vol(K)V_n(TK_1,\ldots,TK_n).
\]
In particular, for any three convex bodies $K,L,M\subset\R^n$ and $0\le j\le n$
we have
\[
\binom{2n}{n}V_{2n}(\Delta K[n],i_1L[j],i_2M[n-j])
=\vol(K)V_n(L[j],-M[n-j]).
\]
\end{lemma}

\begin{proof}
Consider the volume-preserving linear transformation
$S:\R^{2n}\to\R^{2n}$ given by
\[
S(x,y)=(x-y,y).
\]
Since $S\Delta=i_2$ and $P_1S=T$, we have, by
\eqref{eq:projection formula},
\begin{align*}
    \binom{2n}{n}V_{2n}(\Delta K[n],K_1,\ldots,K_n) &=\binom{2n}{n}V_{2n}(i_2K[n],SK_1,\ldots,SK_n) \\
    &=\vol(K)V_n(TK_1,\ldots,TK_n).
\end{align*}
The second assertion follows since $Ti_1=\mathrm{Id}$ and
$Ti_2=-\mathrm{Id}$.
\end{proof}

\begin{lemma}\label{lem:cartesian product}
Let $K,L,M\subset\R^n$ be three convex bodies and let $0 \leq j \leq n$. Then
\[
 \binom{2n}{n}V_{2n}((K\times K)[n],i_1L[j],i_2M[n-j]) 
 =\binom{n}{j}V_n(K[n-j],L[j])V_n(K[j],M[n-j]).
\]
\end{lemma}

\begin{proof}
Writing $K\times K=i_1K+i_2K$, and using multilinearity,
one has
\[
 V_{2n}((K\times K)[n],i_1L[j],i_2M[n-j]) =\sum_{k=0}^n\binom{n}{k}
V_{2n}(i_1K[k],i_2K[n-k],i_1L[j],i_2M[n-j]).
\]
Since the mixed volume vanishes whenever more than $n$ of
its arguments lie in the same $n$-dimensional subspace,
the only non-vanishing term in the above sum corresponds to
$k=n-j$. Thus, using once again \eqref{eq:projection formula},
we obtain

\begin{align*}
 &\binom{2n}{n}V_{2n}((K\times K)[n],i_1L[j],i_2M[n-j])\\
 &\quad =\binom{2n}{n}\binom{n}{j}
V_{2n}(i_1K[n-j],i_1L[j],i_2K[j],i_2M[n-j])\\
&\quad =\binom{n}{j}V_n(K[n-j],L[j])V_n(K[j],M[n-j]),
\end{align*}
as claimed.
\end{proof}

\begin{proof}[Proof of Theorem~\ref{thm:three bodies}]
Combining \eqref{eq:key monotonicity} with
Lemmas~\ref{lem:diagonal} and~\ref{lem:cartesian product},
we obtain
\[
\vol(K)V_n(L[j],-M[n-j])
\leq \binom{n}{j}V_n(K[n-j],L[j])V_n(K[j],M[n-j]),
\]
as desired.
\end{proof}

\section{Applications and variations}
\label{sec:more-cor}

\subsection{Quermassintegrals and the Rogers-Shephard inequality}
\label{sec:quermass}

Let us demonstrate how Theorem \ref{thm:three bodies} strengthens some well-known classical inequalities. 
First, recall that by Corollary~\ref{cor:inclusion}, whenever $K\subseteq L \subset \R^n$
one has for any convex body $M\subset\R^n$,
\[
 \frac{1}{\vol(L)}V(L[j],-M[n-j])
 \leq \binom nj\frac{1}{\vol(K)}V(K[j],M[n-j]).
\]
Taking $M=B_2^n$, and replacing $j$ by $n-j$, we recover a sharp
inequality of Fradelizi, Giannopoulos and Meyer~\cite[Theorem~3.1]{FGM},
\[
 \frac{W_j(L)}{\vol(L)}
 \leq \binom nj\frac{W_j(K)}{\vol(K)},
\]
where $W_j$ denotes the $j$-th quermassintegral. In particular,
for $j=1$ we recover the classical inequality of Wills~\cite{Wills},
\[
 \frac{\vol(K)}{\vol_{n-1}(\partial K)}
 \leq n\frac{\vol(L)}{\vol_{n-1}(\partial L)}.
\]

Fradelizi, Giannopoulos and Meyer in fact proved a stronger
nonlinear inequality, which they observed extends to mixed volumes
with zonoids~\cite[p.~171]{FGM}. We note (again) that
Corollary~\ref{cor:inclusion} with $-M$ replaced by $M$ follows
immediately from the inequality of Lehmann and Xiao~\cite{LX}.
That this also gives the above inequality for quermassintegrals
 seems to have gone unnoticed.

\medskip

Secondly,
applying Theorem~\ref{thm:three bodies} to $K\cap L$, $L$ and $K$,
using continuity if necessary, we obtain the following term-by-term
refinement of the two-body Rogers-Shephard inequality.

\begin{corollary}\label{cor:term-by-term-included}
Let $n\geq2$, let $K,L\subset\R^n$ be convex bodies with nonempty
intersection and let $1\leq j\leq n-1$. Then
\[
 \vol(K\cap L)V(L[j],-K[n-j])
 \leq \binom nj V((K\cap L)[n-j],L[j])V((K\cap L)[j],K[n-j]).
\]
\end{corollary}

By monotonicity of mixed volumes, the two factors on the right-hand
side involving $K\cap L$ are bounded above by $\vol(L)$ and $\vol(K)$,
respectively. We thus obtain
\[
 \vol(K\cap L)V(L[j],-K[n-j])\leq\binom nj\vol(L)\vol(K).
\]
Multiplying by $\binom nj$, and summing over $j=0,\ldots,n$
(the endpoint inequalities follow by monotonicity of volume),
we recover the classical Rogers-Shephard inequality \cite{RS58},
\begin{equation*}
 \vol(K\cap L)\vol(K-L)\leq\binom{2n}{n}\vol(K)\vol(L).
\end{equation*}
While the above term-by-term inequality follows readily from
a two-body adaptation of the argument of Kotrbat\'y and
Mouamine~\cite{KM}, the strengthening given in
Corollary~\ref{cor:term-by-term-included} is, to the best
of our knowledge, new.

\medskip 
When $K=L$ is a simplex, equality holds simultaneously for all $j$,
both in Corollary~\ref{cor:term-by-term-included},  and in its
consequence obtained by monotonicity. Thus any nonnegative linear
combination of these inequalities gives a sharp inequality.
As in~\cite{AP}, some of the resulting expressions admit a geometric
interpretation as volumes of higher-dimensional bodies constructed
from the original $n$-dimensional ones. We do not pursue this
direction here, as the motivation for such constructions was
largely to derive inequalities in dimension $n$ from volume
estimates in higher dimensions.

\subsection{Ruzsa's triangle inequality, reflected and unreflected}
\label{sec:ruzsa}

Ruzsa's triangle inequality, originally formulated for finite
sets~\cite{Ruzsa}, has the following continuous analogue
(see, e.g.,~\cite[\S5]{FMZ}). For any three compact sets
$K,L,M\subset\R^n$, one has
\[
 \vol(K)\vol(L-M)\leq\vol(K+L)\vol(K+M).
\]
For convex bodies one may also
replace $L-M$ by $L+M$. In fact, Fradelizi, Madiman and
Zvavitch~\cite[proof of Proposition~4.6]{FMZ} prove this last
inequality term-by-term using mixed volumes.

\medskip 
As another application of our main theorem we find a sharp bound for the deficit
in the reflected Ruzsa's inequality
for convex bodies of prescribed volumes. In addition, by a strengthening of the inequality of Lehmann and Xiao, which we prove in the next section, we can give sharp bounds for the deficit
in the unreflected version of Ruzsa's inequality. Both results are summarized in the following theorem. We mention that whenever we use the term `homothetic' we mean `positively homothetic'.

\begin{theorem}\label{cor:ruzsa}
Let $n\geq2$. Among triples of convex bodies $K,L,M\subset\R^n$
of prescribed positive volumes, the quantity
$ \vol(K+L)\vol(K+M)-\vol(K)\vol(L-M)$
is minimized if and only if $K,L,M$ are positive homothets of a
common simplex.  In particular, for any three convex bodies $K,L,M\subset\R^n$,
\begin{align}
 \vol(K+L)\vol(K+M)
 &\geq \vol(K)\vol(L-M)\notag\\
 &\quad+\left(4^n-\binom{2n}{n}\right)
 \vol(K)\sqrt{\vol(L)\vol(M)}.\label{eq:sharp ruzsa}
 \end{align}
 The unreflected quantity $ \vol(K+L)\vol(K+M)
 - \vol(K)\vol(L+M)$ is minimized if and only if $K, L, M$ are homothetic, and one has
\begin{align}
 \vol(K+L)\vol(K+M)
 &\geq \vol(K)\vol(L+M)\notag\\
 &\quad+(4^n-2^n)\vol(K)\sqrt{\vol(L)\vol(M)}.\label{eq:sharp ruzsa plus}
\end{align}
\end{theorem}
Note that for $K=L=M$, the first inequality is precisely the
Rogers-Shephard inequality, while the second is an identity.

\medskip

We shall in fact prove a somewhat stronger assertion. For prescribed
volumes, the minimizing triples in Theorem~\ref{cor:ruzsa} minimize
simultaneously all the coefficients of the corresponding polynomial
\[
 P_\pm^{K,L,M}(s,t)=\vol(K+sL)\vol(K+tM)-\vol(K)\vol(sL\pm tM),
 \qquad s,t\geq0.
\]
When $K,L,M$ are fixed, we shall omit them from the notation.
In the proof of \eqref{eq:sharp ruzsa plus} we will use the inequality
\begin{equation}\label{eq:equation_from_the_future}
\begin{aligned}
 &\binom nj V(K[n-j],L[j])V(K[j],M[n-j])\\
 &\quad\geq \vol(K)\left[V(L[j],M[n-j])
 +\left(\binom nj-1\right)\vol(L)^{\frac jn}\vol(M)^{\frac{n-j}n}\right], 
\end{aligned}
\end{equation}
proved in Theorem \ref{thm:LX-remainder} in Section \ref{sec:LX-remainder}. Note  that equality holds in \eqref{eq:equation_from_the_future} if $K = L = M$.

\begin{proof}[Proof of Theorem \ref{cor:ruzsa}]
We denote by $[s^it^j]Q$ the coefficient of $s^it^j$ in any polynomial $Q(s,t)$.
Note that only the coefficients of $P_\pm$ of total degree $n$ can depend on the
choice of sign. For $0\leq i,j\leq n$ with $i+j\ne n$,
the classical
mixed volume inequality (see~\cite[\S7.4]{Schneider}) gives
\[
\begin{aligned}
 [s^it^j]P_\pm
 &=\binom ni\binom nj V(K[n-i],L[i])V(K[n-j],M[j])\\
 &\geq\binom ni\binom nj
 \vol(K)^{2-\frac{i+j}{n}}\vol(L)^{\frac in}\vol(M)^{\frac jn} =: [s^it^j]R_\pm,
\end{aligned}
\]
with equality if $K,L,M$ are homothetic. By this we have defined the $(i,j)$ coefficients, for $i+j \neq n$, of new polynomials $R_\pm$, which will be lower bounds for $P_\pm$. 
We complete the definition of the polynomials $R_\pm(s,t)$ by setting $[s^it^{n-i}]R_- = 0$ and $[s^it^{n-i}]R_+ = \binom ni\left(\binom ni-1\right) \vol(K)\vol(L)^{\frac i    n}\vol(M)^{\frac {n-i}n}$ for all $0 \leq i \leq n$.   The reason for choosing these coefficients will become clear below. Note that since by assumption the volumes $\vol(K), \vol(L), \vol(M)$ are prescribed, $R_\pm$ does not depend on $K,L,M$. 

\medskip 
As for the coefficients of $P_\pm$ of total degree $n$, one has
\[
\begin{aligned}
 [s^i t^{n-i}]P_\pm
 =\binom ni^{\!2}V(K[n-i],L[i])V(K[i],M[n-i])
 -\binom ni\vol(K)V(L[i],(\pm M)[n-i]).
\end{aligned}
\]
For $i=0,n$ these coefficients vanish. For $1\leq i\leq n-1$,
the claim $[s^it^{n-i}]P_- \geq 0 = [s^it^{n-i}]R_-$ is precisely the assertion of
Theorem~\ref{thm:three bodies}, and equality holds when $K,L$, and $M$ are all homothetic to the same simplex.
For $P_+$, the claim $[s^it^{n-i}]P_+ \geq [s^i t^{n-i}]R_+$ is precisely \eqref{eq:equation_from_the_future}, and equality holds when $K,L,M$ are homothetic. Summing the coefficients for $R_{-}$ gives
\[ 
 P_{-}(s,t)\ge \sum_{i + j\neq n} \binom{n}{i}\binom{n}{j} s^i t^j \vol(K)^{2-\frac{i+j}{n}} \vol(L)^{\frac{i}{n}}   \vol(M)^{\frac{j}{n}}.
\]
Setting $s = t = 1$, pairing $(i,j)$ with $(n-i,n-j)$ and using the arithmetic-geometric mean inequality gives \eqref{eq:sharp ruzsa}. Similarly, we bound $P_+(s,t)$ with the same quantity, with the additional terms 
\[ 
 \sum_{j=0}^n \binom{n}{j}\left(\binom{n}{j}-1\right)s^{n-j} t^j \vol(K) \vol(L)^{\frac{n-j}{n}}   \vol(M)^{\frac{j}{n}}.
\]
Using the same pairing and the arithmetic-geometric mean inequality again, we obtain \eqref{eq:sharp ruzsa plus}. 

\medskip

So far, we have established $P_\pm \geq R_\pm$ term-by-term. Since $R_\pm$ are nonnegative for $s,t > 0$, setting $s = t = 1$ we recover a term-by-term proof of Ruzsa's triangle inequality, in both reflected and unreflected forms. We have also noted some of the equality cases of these inequalities. We proceed to show that they are exhaustive. 

\medskip 

Let $K,L,M$ be convex bodies of the prescribed volumes which minimize
$P_\pm^{K,L,M}(1,1)$, for either choice of sign. By the equality cases noted
above, the lower bound $R_\pm(1,1)$ is attained, and hence
$P_\pm^{K,L,M}(1,1)=R_\pm(1,1)$. Since $P_\pm\geq R_\pm$ term-by-term, all
terms must be equal.
Considering the $i=1,j=0$ term (i.e. the coefficient of $s$), we have
\[
    n V(K[n-1],L) \vol(K) = [s]P^{K,L,M}_\pm = [s]R_\pm = n \vol(K)^{2-\frac1n} \vol(L)^{\frac1n} .
\]
This is the equality case of Minkowski's first inequality, and thus $K$ and $L$ are homothetic. The same argument for the coefficient $i=0,j=1$ shows that $K$ and $M$ are homothetic. 

\medskip 
To complete the proof for $P_-$ it remains to determine when, for $K,L,M$ homothetic, the coefficients of total degree $n$ all vanish.
By homogeneity and translation invariance we may assume $K = L = M$. 
Being nonnegative,
the coefficients $[s^j t^{n-j}]P_-$ vanish if and only if their sum,
\[
 \vol(K)\left(\binom{2n}{n}\vol(K)-\vol(K-K)\right) ,
\]
vanishes.
By the equality case of the Rogers-Shephard inequality \cite{RS57}, this happens precisely when $K$ is a simplex. This completes the proof of the theorem. 
\end{proof}

\subsection{A refinement of the Lehmann–Xiao inequality}
\label{sec:LX-remainder}

We now turn to the refinement of the inequality of Lehmann
and Xiao announced in the introduction. It was the comparison
of the deficits in the two versions of Ruzsa's triangle
inequality that led us to this result, which we believe to be
of independent interest.

\begin{theorem}\label{thm:LX-remainder}
Let $n\geq 2$, let $K,L,M\subset\R^n$ be convex bodies and let
$1\leq j\leq n-1$. Then
\begin{equation}\label{eq:LX-remainder}
\begin{aligned}
 &\binom nj V(K[n-j],L[j])V(K[j],M[n-j])\\
 &\quad\geq \vol(K)\left[V(L[j],M[n-j])
 +\left(\binom nj-1\right)\vol(L)^{\frac jn}\vol(M)^{\frac{n-j}n}\right].
\end{aligned}
\tag{\ref{eq:equation_from_the_future}}
\end{equation}
The constant $\binom nj-1$ is sharp. For $n\geq3$, equality holds
if and only if $K,L,M$ are homothetic. For $n=2$, equality holds
if and only if $K$ is homothetic to
$\vol(L)^{-1/2}L+\vol(M)^{-1/2}M$.
\end{theorem}

The proof requires only a slight modification of the argument of
Lehmann and Xiao~\cite[Theorem~5.9]{LX}. Indeed, following an idea of
Alesker, Dar and Milman~\cite{ADM} in their proof of certain cases
of the Alexandrov-Fenchel inequality, Lehmann and Xiao used mass
transportation to reduce the mixed volume inequality to a pointwise
inequality for mixed discriminants. Here we strengthen the mixed discriminant inequality, and then by modifying the density transported to $K$ we can
produce the sharpened inequality for mixed volumes.
 
\medskip 

We begin by stating and proving the following inequality for mixed
discriminants. Recall that the mixed discriminant $D$ is the
unique symmetric $n$-linear form on the space of real symmetric
$n\times n$ matrices satisfying $D(A[n])=\det A$, where we
use the same notation for repeated arguments as for mixed
volumes. For more information on mixed
discriminants and inequalities they satisfy, see \cite[Chapter 5.5]{Schneider}. 

\begin{lemma}\label{lem:disc-remainder}
Let $n\geq 2$, let $A_1,A_2,A_3$ be real symmetric positive
definite $n\times n$ matrices, and let $1\leq j\leq n-1$.
Then
\begin{equation}\label{eq:disc-remainder}
\begin{aligned}
 &\binom nj D(A_1[n-j],A_2[j])D(A_1[j],A_3[n-j])\\
 &\quad\geq \det A_1\left[D(A_2[j],A_3[n-j])
 +\left(\binom nj-1\right)
 (\det A_2)^{\frac jn}(\det A_3)^{\frac{n-j}n}\right].
\end{aligned}
\end{equation}
 The constant $\binom nj-1$ is sharp. For $n\geq 3$, equality
holds if and only if $A_1,A_2,A_3$ are proportional.
For $n=2$, equality holds if and only if $A_1$ is proportional to
\[
 (\det A_2)^{-1/2}A_2+(\det A_3)^{-1/2}A_3.
\]
\end{lemma}

\begin{remark}
    The case $n=2$ of the inequality is not used below, but we include it since it resonates nicely with the equality case of the theorem. 
\end{remark}

\begin{proof}
By a simultaneous change of coordinates and homogeneity, we may
assume that $A_1=I$, that $A_2$ is diagonal, and that
$\det A_2=\det A_3=1$. For each $j$-element subset $S$ of $\{1,\ldots,n\}$, denote by
$a_S$ and $b_S$ the principal minors of $A_2$ and $A_3$ indexed
by $S$ and $S^c$, respectively. Expanding $\det(I+sA_2+tA_3)$
and comparing coefficients, we obtain
\[
 \binom nj D(I[n-j],A_2[j])=\sum_S a_S,
 \qquad
 \binom nj D(I[j],A_3[n-j])=\sum_S b_S,
\]
and
\[
 \binom nj D(A_2[j],A_3[n-j])=\sum_S a_Sb_S.
\]
Thus,~\eqref{eq:disc-remainder} amounts to showing that
\[
 \left(\sum_S a_S\right)\left(\sum_T b_T\right)
 -\sum_S a_Sb_S
 =\sum_{S\ne T}a_Sb_T
 \geq \binom nj\left(\binom nj-1\right).
\]

We shall apply the arithmetic-geometric mean inequality to the
terms in the above sum. To this end, we first observe that
\[
 \prod_S a_S=1 \qquad\text{and}\qquad \prod_T b_T\geq 1.
\]
The first identity follows immediately from the fact that
$A_2$ is diagonal and has determinant one. To see the second,
write $A_3=RR^T$, with $R$ lower triangular. 
By the Cauchy-Binet formula,
\[
 b_T\geq\prod_{i\in T^c}R_{ii}^2,
\]
and hence
\[
 \prod_T b_T
 \geq\left(\prod_{i=1}^n R_{ii}^2\right)^{\binom{n-1}{j}}
 =(\det A_3)^{\binom{n-1}{j}}=1.
\]
The desired inequality now follows from the arithmetic-geometric
mean inequality, since each $a_S$ and each $b_T$ occurs precisely
$\binom nj-1$ times in the products $a_Sb_T$ with $S\ne T$.

\medskip 
We turn to the equality cases. For $n=2$, under our normalization,
the inequality reduces to
\[
 \operatorname{tr}(A_2A_3)\geq 2.
\]
Since $A_2^{1/2}A_3A_2^{1/2}$ is positive definite with
determinant one, equality holds if and only if $A_3=A_2^{-1}$.
Since $A_2$ is diagonal with determinant one, we have
\[
 A_2+A_2^{-1}=(\operatorname{tr} A_2)I.
\]
Conversely, if $A_2+A_3=cI$, then
$
 1=\det A_3=\det(cI-A_2)
 =c^2-c\operatorname{tr} A_2+1,
$
so that $c=\operatorname{tr} A_2$ and hence $A_3=A_2^{-1}$.
Undoing the normalization gives the asserted equality condition.

\medskip 
Assume now that $n\geq 3$. Equality in the arithmetic-geometric
mean inequality implies that all the products $a_Sb_T$ with
$S\ne T$ coincide. Since $\binom nj\geq 3$, given any two
$j$-element subsets $S,S'$, we may choose $T$ distinct from
both, so that
\[
 a_Sb_T=a_{S'}b_T.
\]
Thus all the $a_S$ coincide, and hence so do all the diagonal
entries of $A_2$. It follows that, in the original coordinates,
$A_2$ is proportional to $A_1$. Interchanging $A_2$ and $A_3$
and replacing $j$ by $n-j$, we conclude that $A_3$ is also
proportional to $A_1$.
Conversely, equality clearly holds whenever all three matrices
are proportional. This completes the proof of the lemma.
\end{proof}

\begin{proof}[Proof of Theorem \ref{thm:LX-remainder}]
 
By homogeneity we may assume that $\vol(K)=\vol(L)=\vol(M)=1$.
Assume that $n\geq3$.  For each of the three bodies we
may transport any smooth positive probability density on $\R^n$
to the uniform measure on the interior of the body by the gradient
of a smooth strictly convex function~\cite[Theorem~1.1]{CF}. We emphasize that the discontinuity of the uniform measures at the boundaries should not bother the meticulous reader, since the targets are the interiors of the bodies, on which the densities are constant.
Denote the corresponding Hessians by $H_K,H_L,H_M$, respectively.
Their determinants are precisely the densities we prescribed.
Moreover,
\[
 \int_{\R^n}D(H_K[n-j],H_L[j])\,dx=V(K[n-j],L[j]),
\]
and similarly for any other pair of bodies. Indeed, by
\cite[Proposition~2.2 (ii)]{ADM}, for $s,t>0$ the gradient of the
corresponding linear combination of the two functions maps $\R^n$
onto the interior of $sK+tL$. The identity follows by a change of
variables and comparison of coefficients.

\medskip 

For $L$ and $M$ we choose the same density $\rho$, so that
$\det H_L=\det H_M=\rho$. For $K$ we add the remainder term to
the mixed discriminant before normalizing, that is, we choose
\[
 \det H_K=
 \frac{D(H_L[j],H_M[n-j])+\left(\binom nj-1\right)\rho}
 {V(L[j],M[n-j])+\binom nj-1},
\]
this is well-defined by the previous identity.
The point of this choice is that~\eqref{eq:disc-remainder} now reads
\[
 \binom nj D(H_K[n-j],H_L[j])D(H_K[j],H_M[n-j])
 \geq (\det H_K)^2\left(V(L[j],M[n-j])+\binom nj-1\right).
\]
Taking square roots, integrating and applying the Cauchy-Schwarz
inequality on the left-hand side, we obtain~\eqref{eq:LX-remainder},
since $\int_{\R^n}\det H_K\,dx=1$.

\medskip 

Clearly equality holds for homothetic bodies. Conversely, equality
in~\eqref{eq:LX-remainder} forces equality in~\eqref{eq:disc-remainder}
almost everywhere, and hence, by continuity, everywhere.
Thus, by Lemma~\ref{lem:disc-remainder}, the three Hessians are
pointwise proportional. Since $\det H_L=\det H_M$, we have
$H_L=H_M$. In particular,
\[
 D(H_L[j],H_M[n-j])=\det H_L=\rho,
\]
and, upon integration, $V(L[j],M[n-j])=1$.
Substituting into our expression for $\det H_K$, we obtain
$\det H_K=\rho$, and hence $H_K=H_L$ as well.
The three gradients thus differ by constant vectors, so that
$K,L,M$ are translates of one another.

\medskip

For the case $n = 2$ there is a simpler and more direct argument. Indeed, 
we apply Minkowski's first inequality to $K$ and
$tL+t^{-1}M$. For any $t>0$ we get
\[
 \left(tV(K,L)+\frac1t V(K,M)\right)^2
 \geq \vol\left(tL+\frac1t M\right)
 =t^2+\frac1{t^2}+2V(L,M)\geq 2+2V(L,M).
\]
Minimizing the left-hand side over $t>0$ gives $4V(K,L)V(K,M)$,
as desired. For equality to hold we must have $t=1$  
and $K$ must be homothetic to $L+M$. Conversely, if $K$ is homothetic
to $L+M$ then $V(K,L)=V(K,M)$ and equality holds throughout (with $t=1$).
\end{proof}

\section{Multilinear extensions and applications}\label{sec:multilinear}

The product-space argument in Section~\ref{sec:proof of three bodies}
admits a  natural extension where the repeated copies of $K$ (say)
are replaced by different bodies. To this end, the product space argument in $\R^{2n}$ in the proof can 
 be replaced by a similar argument in higher dimensions. Such an extension was already noted by Kotrbat\'y and
Mouamine~\cite{KM}, and developed further by Fry\v{s}, Kotrbat\'y,
Mouamine, and Wang~\cite{FKMW},  see also
Friedland, Putterman, and Szusterman~\cite{FPS}.
    When all the bodies
coincide, the latter extension yields the higher-order Godbersen
inequality conjectured by Schneider~\cite[p.~537]{Schneider2000}. In this section we give a multilinear extension of their inequalities. 
\medskip 

In what follows we write $V_d$ for mixed volume in $\R^d$, and omit the subscript when
$d=n$. For a list $K_1,\ldots,K_n$ and $I\subseteq[n]=\{1,\ldots,n\}$,
write $K_I=(K_i)_{i\in I}$. Empty lists are omitted, and a linear map
applied to a list acts on each of its members. 

\begin{theorem}\label{thm:two-factor}
Let $n\ge2$ and $0\le j\le n$. Let $K_1,\ldots,K_n$,
$L_1,\ldots,L_j$, and $M_{j+1},\ldots,M_{n}$ be convex bodies in $\R^n$.
Then
\begin{equation}\label{eq:two-factor}
\begin{aligned}
&V_n(K_1,\ldots,K_n)\,
 V_n(-L_1,\ldots,-L_j,M_{j+1},\ldots,M_{n})\\
&\qquad\le
\sum_{\substack{I\subseteq[n]\\|I|=j}}
 V_n(K_{I^c},L_1,\ldots,L_j)\,
 V_n(K_I,M_{j+1},\ldots,M_{n}).
\end{aligned}
\end{equation}
In particular, taking $K_1=\cdots=K_n=K$ gives
\begin{equation}\label{eq:repeated}
\begin{aligned}
&\vol(K)\,V_n(-L_1,\ldots,-L_j,M_{j+1},\ldots,M_{n})\\
&\qquad\le
\binom nj
 V_n(K[n-j],L_1,\ldots,L_j)\,
 V_n(K[j],M_{j+1},\ldots,M_{n}).
\end{aligned}
\end{equation}
\end{theorem}

Taking all $L_i=L$ and all $M_i=M$ in \eqref{eq:repeated} recovers
the three-body inequality of Theorem~1.1. Without the reflections,
\eqref{eq:repeated} is the case $m=n$ of Hu and Xiao's inequality
\cite[Proposition~2.11]{HX}. 
Moreover, using \eqref{eq:repeated} and letting all $M_i = K$ as well, we obtain the following corollary that was announced in the introduction.
\begin{corollary}\label{cor:god-multibody}
Let $n\ge 2$, $1 \leq j \leq n-1$, and let $L_1, \ldots, L_j, K\subset \R^n$ be convex bodies. Then
\[
  V(L_1, \ldots, L_j,-K[n-j])
 \le \binom nj  V(L_1, \ldots, L_j,K[n-j]).
\]
\end{corollary}
 
We prove Theorem~\ref{thm:two-factor}
as a special case of the following higher dimensional extension. For $m\ge1$, let $i_1,\ldots,i_m:\R^n\to(\R^n)^m$ be the coordinate
embeddings and let $\Delta(x)=(x,\ldots,x)$ be the diagonal embedding.

\begin{theorem}\label{thm:power}
Let $n\ge2$ and $m\ge1$. Let $K_1,\ldots,K_n$ and
$L_1,\ldots,L_{mn}$ be convex bodies in $\R^n$.
Fix an ordered partition $(J_0,\ldots,J_m)$ of $[mn]$ with
$|J_r|\le n$ for every $r$. Then
\begin{equation}\label{eq:power}
\begin{aligned}
&V_n(K_1,\ldots,K_n)\,
 V_{mn}(-\Delta L_{J_0},i_1L_{J_1},\ldots,i_mL_{J_m})\\
&\qquad\le
\frac{(n!)^m}{(mn)!}
\sum_{(I_0,\ldots,I_m)}
\prod_{r=0}^m V_n(K_{I_r},L_{J_r}),
\end{aligned}
\end{equation}
where the sum runs over the ordered partitions of $[n]$ satisfying
$|I_r|+|J_r|=n$ for $0\le r\le m$. Empty parts are allowed.
The constant is sharp for every admissible partition $(J_0,\ldots,J_m)$.
\end{theorem}

\begin{proof}
In $(\R^n)^{m+1}$, to avoid abusing notation, we let $e_0,\ldots,e_m$ be the coordinate embeddings
and let $D$ be the diagonal embedding. Write
$\mathcal L=(e_0L_{J_0},\ldots,e_mL_{J_m})$ for the list of embedded bodies.
The inclusions $DK_i\subseteq K_i^{m+1}$ give
\begin{equation}\label{eq:monotonicity}
V_{(m+1)n}(DK_1,\ldots,DK_n,\mathcal L)
\le
V_{(m+1)n}(K_1^{m+1},\ldots,K_n^{m+1},\mathcal L).
\end{equation}

Consider the volume-preserving shear
\[
T(x_0,x_1,\ldots,x_m)
=(x_0,x_1-x_0,\ldots,x_m-x_0),
\]
and let $\pi$ be projection onto the last $m$ factors. Then
$TD=e_0$, $\pi Te_0=-\Delta$, and $\pi Te_r=i_r$ for $r\ge1$.
The mixed-volume projection formula
\cite[Theorem~5.3.1]{Schneider} therefore yields
\[
\begin{aligned}
&\binom{(m+1)n}{n}
 V_{(m+1)n}(DK_1,\ldots,DK_n,\mathcal L)\\
&\qquad=
V_n(K_1,\ldots,K_n)\,
V_{mn}(-\Delta L_{J_0},i_1L_{J_1},\ldots,i_mL_{J_m}).
\end{aligned}
\]

For the right-hand side of \eqref{eq:monotonicity}, expand
$K_i^{m+1}=e_0K_i+\cdots+e_mK_i$ by multilinearity.
Each term assigns every index $i\in[n]$ to one coordinate factor,
and hence determines an ordered partition $(I_0,\ldots,I_m)$.
A term vanishes if more than $n$ arguments lie in one coordinate
subspace. Since there are $(m+1)n$ arguments altogether, the only
possibly nonzero terms satisfy $|I_r|+|J_r|=n$ for every $r$.
Applying the projection formula in each factor gives
\[
\begin{aligned}
&V_{(m+1)n}(K_1^{m+1},\ldots,K_n^{m+1},\mathcal L)\\
&\qquad=
\frac{(n!)^{m+1}}{((m+1)n)!}
\sum_{(I_0,\ldots,I_m)}
\prod_{r=0}^m V_n(K_{I_r},L_{J_r}).
\end{aligned}
\]
Multiplying \eqref{eq:monotonicity} by $\binom{(m+1)n}{n}$
proves \eqref{eq:power}.

\medskip

For sharpness, take all bodies equal to a full-dimensional simplex $S$.
Writing $k_r=n-|J_r|$, the sum on the right has
$\binom{n}{k_0,\ldots,k_m}$ identical terms, each equal to
$\vol(S)^{m+1}$. Equality is exactly the simplex case of the
higher-order Godbersen formula
\cite[Theorem~1.5 and Remark~1.6]{FKMW}.
\end{proof}

\begin{proof}[Proof of Theorem~\ref{thm:two-factor}]
For $m=1$, both $i_1$ and $\Delta$ are the identity. Letting $J_0 = \{1, \ldots, j\}$ (corresponding to $L$-bodies) 
and $J_1 = \{j+1, \ldots, n\}$ (corresponding to $M$-bodies)  in
Theorem~\ref{thm:power} gives \eqref{eq:two-factor}.
\end{proof}

While Theorem \ref{thm:power} with specific choices of bodies implies several known and even improved inequalities, in this note we content ourselves with providing just one more such application, which is a reflected analogue of the so-called local
Alexandrov-Fenchel inequality from \cite[Lemma~2.1]{FGM}.
Fix convex bodies $Q_1,\ldots,Q_{n-2}\subset\R^n$ and put
\[
W(X,Y)=V(X,Y,Q_1,\ldots,Q_{n-2}).
\]

\begin{proposition}\label{prop:comparison}
For convex bodies $K,L\subset\R^n$, and $n\ge2$,
\begin{equation}\label{eq:quadratic}
W(K,L)W(K,-L)
\le(n-1)W(K,L)^2+W(K,K)W(L,L).
\end{equation}
\end{proposition}

\setlength{\abovedisplayskip}{6pt plus 2pt minus 2pt}
\setlength{\belowdisplayskip}{6pt plus 2pt minus 2pt}
\setlength{\abovedisplayshortskip}{3pt plus 1pt}
\setlength{\belowdisplayshortskip}{3pt plus 1pt minus 1pt}
\setlength{\parskip}{1pt}

\begin{proof}
Put $\cQ=(Q_1,\ldots,Q_{n-2})$, and let $\widehat{\cQ}_i$ be this
list with $Q_i$ omitted. Apply Theorem~\ref{thm:two-factor} with
$j=n-1$, $(K_1,\ldots,K_n)=(K,L,\cQ)$,
$(L_1,\ldots,L_{n-1})=(K,\cQ)$, and $M_n=L$.
Expanding the sum gives
\[
\begin{aligned}
W(K,L)W(K,-L)\le{}&W(K,L)^2+W(K,K)W(L,L)\\
&+\sum_{i=1}^{n-2}
V(K,Q_i,Q_i,\widehat{\cQ}_i)\,
V(K,L,L,\widehat{\cQ}_i).
\end{aligned}
\]
The sum is empty when $n=2$. For each $i$, Alexandrov-Fenchel with
fixed arguments $(K,\widehat{\cQ}_i)$ bounds the corresponding product
by $V(L,Q_i,K,\widehat{\cQ}_i)^2=W(K,L)^2$, proving
\eqref{eq:quadratic}. 
\end{proof}

\begin{corollary}\label{cor:local}
For convex bodies $A,K,L\subset\R^n$,
\begin{equation}\label{eq:local-remainder}
\begin{aligned}
&W(A,A)\left(W(K,-L)
  +(n-2)\sqrt{W(K,K)W(L,L)}\right)\\
&\qquad\le 2(n-1)W(A,K)W(A,L).
\end{aligned}
\end{equation}
In particular,
\begin{equation}\label{eq:local}
W(A,A)W(K,-L)\le 2(n-1)W(A,K)W(A,L).
\end{equation}
\end{corollary}

\noindent One may check that the constant $2(n-1)$ is sharp in both inequalities, we omit this calculation.

\begin{proof}
By independently rescaling $K$ and $L$, while keeping the background
bodies fixed, we may assume that $W(A,K)=W(A,L)=1$. Without reflection, the arithmetic-geometric mean and Alexandrov-Fenchel inequalities give
\[
\begin{aligned}
&2W(A,A)\bigl(W(K,L)+\sqrt{W(K,K)W(L,L)}\bigr)\\
&\qquad\le W(A,A)W(K+L,K+L)
\le W(A,K+L)^2=4.
\end{aligned}
\]

To estimate the reflected term, divide \eqref{eq:quadratic} by
$W(K,L)>0$ and use
$W(K,L)^2\ge W(K,K)W(L,L)$ to obtain
\begin{equation}\label{eq:square-root}
\begin{aligned}
W(K,-L)
&\le (n-1)W(K,L)+\sqrt{W(K,K)W(L,L)}.
\end{aligned}
\end{equation}
Combining this with the preceding estimate yields
\[
\begin{aligned}
&W(A,A)\bigl(W(K,-L)
  +(n-2)\sqrt{W(K,K)W(L,L)}\bigr)\\
&\qquad\le
(n-1)W(A,A)\bigl(W(K,L)+\sqrt{W(K,K)W(L,L)}\bigr)\le 2(n-1).
\end{aligned}
\]
Undoing the normalization proves \eqref{eq:local-remainder}.
\end{proof}

\begin{remark}
   For $n=2$, taking
$A=\sqrt{\vol(L)}\,K+\sqrt{\vol(K)}\,L$ recovers
the inequality of Fradelizi-Madiman-Zvavitch
\cite[Theorem~5.4]{FMZ}. 
\end{remark}

\section{Remarks surrounding the Rogers-Shephard  inequality}
\label{sec:conjugate-RS}

We conclude with another instance in which the effect of a reflection is somewhat unexpected. For convex bodies \(K,L\subset\mathbb R^n\) with the same centroid, the classical Rogers-Shephard inequality admits a reverse, known as the Rogers-Shephard-Spingarn inequality (see \cite{Spingarn,MP}),
\[
 \vol(K)\vol(L)\leq\vol(K\cap L)\vol(K-L).
\]

Recently, Milman, Nakamura and Tsuji \cite[Corollary~1.2]{MNT}
showed, as a consequence of their Gaussian conjugate
Rogers-Shephard inequality, that one may replace $K-L$ by $K+L$.
It is rather curious that we encounter here precisely the same
change of sign as in passing from the inequality of Lehmann and
Xiao \cite{LX} to Theorem~\ref{thm:three bodies}, only in the
opposite direction. Taken together, the above-mentioned results give, for
either choice of sign,
\[
 \vol(K)\vol(L)
 \leq \vol(K\cap L)\vol(K\pm L)
 \leq \binom{2n}{n}\vol(K)\vol(L).
\]
For the minus sign, taking $K = L$ to be a simplex gives equality in the upper bound. For the plus sign,
equality is never attained by convex bodies with nonempty interior (when $n \geq 2$), and we shall improve the upper bound below.

We also give
a direct elementary proof of the lower bound, namely the inequality of Milman,
Nakamura and Tsuji, avoiding altogether the passage through
the Gaussian setting. In fact, our proof yields a strengthening
of their inequality.
We start with the following result, which is a strengthening of the upper bound.
\begin{proposition} 
Let $K,L \subset \R^n$ be two convex bodies with $\vol(K \cap L) > 0$. Then 
\begin{equation}\label{eq:MNT_strengthening}
\frac{\vol(K+L)}{\sqrt{\vol(K)\vol(L)}}-2^n
\leq \left(\binom{2n}{n}-1\right)
\left(\frac{\sqrt{\vol(K)\vol(L)}}{\vol(K\cap L)}-1\right).
\end{equation}
Equivalently, 
\[\label{eq:sum-intersection-refinement}
\begin{aligned}
\vol(K\cap L) \vol(K+L)
&\le
{\small \left(\binom{2n}{n}-1\right)}\vol(K)\vol(L)\\
&\quad-{\small
\left(\binom{2n}{n}-2^n-1\right)}
\vol(K\cap L)\sqrt{\vol(K)\vol(L)}.
\end{aligned}
\]
Equality holds precisely when $K = L$. 
\end{proposition}

\begin{proof}
Applying Theorem~\ref{thm:LX-remainder} to $K\cap L$, $K$
and $L$ and using monotonicity as in
Corollary~\ref{cor:term-by-term-included}, we get, for $1\leq j\leq n-1$,
\[
 V(K[j],L[n-j])
 \leq \binom nj\frac{\vol(K)\vol(L)}{\vol(K\cap L)}
 -\bigl(\tbinom nj-1\bigr)\vol(K)^{j/n}\vol(L)^{1-j/n}.
\]
Multiplying by $\binom nj$, summing over $1\leq j\leq n-1$, and
applying the arithmetic-geometric mean inequality to the terms of
the remainder corresponding to $j$ and $n-j$, we obtain
\[
\begin{aligned}
 \vol(K+L)-\vol(K)-\vol(L)
 &\leq \left(\binom{2n}{n}-2\right)
 \frac{\vol(K)\vol(L)}{\vol(K\cap L)}\\
 &\quad -\left(\binom{2n}{n}-2^n\right)
 \sqrt{\vol(K)\vol(L)},
\end{aligned}
\]
where we used that
$\sum_{j=1}^{n-1}\binom nj\left(\binom nj-1\right)=\binom{2n}{n}-2^n$.
The claim now follows from the observation that
\[
 \vol(K)+\vol(L)
 \leq \frac{\vol(K)\vol(L)}{\vol(K\cap L)}
       +\sqrt{\vol(K)\vol(L)}.
\]

Indeed, the first term on the right is at least the larger of the
two volumes and the second is at least the smaller. Equality in
this last inequality holds precisely when $K=L$, and the same is
therefore true of our upper bound. Conversely, when $K=L$ both sides of \eqref{eq:MNT_strengthening} vanish.
Note that if
$\vol(K)=\vol(L)$, we may omit this last step and get
$\binom{2n}{n}-2$ in place of $\binom{2n}{n}-1$.
\end{proof}
 
We turn to the lower bound. Following Bianchi \cite{Bianchi}, we
write the cross covariogram of $K$ and $L$ as
\[
 g_{K,L}(x)=\vol(K\cap(L+x)).
\]
In particular, $g_{K,-L}(x)=\vol(K\cap(x-L))$. To see what one might hope for, let us first consider the minus
sign. For convex bodies $K$ and $L$ with the same centroid we have
\[
 \frac{\vol(K)\vol(L)}{\vol(K-L)}
 <
 \left(
 \frac{1}{\vol(K)\vol(L)}
 \int_{\R^n}g_{K,L}(x)^{1+\frac1n}\,dx
 \right)^n
 < \vol(K\cap L).
\]
Indeed, both inequalities follow from Jensen's inequality. For the
first, apply it to the strictly convex function $t\mapsto t^{1+1/n}$
with respect to the uniform probability measure on $K-L$, recalling
that $g_{K,L}$ is nonconstant there and has integral $\vol(K)\vol(L)$.
For the second, note that the probability measure
\[
 \frac{g_{K,L}(x)}{\vol(K)\vol(L)}\,dx
\]
has barycenter at the origin, being the distribution of the
difference of two independent points chosen uniformly in $K$ and
$L$, respectively. By the Brunn-Minkowski inequality, $g_{K,L}^{1/n}$
is concave on $K-L$, and so
\[
 \frac{1}{\vol(K)\vol(L)}
 \int_{\R^n}g_{K,L}(x)^{1+\frac1n}\,dx
 < g_{K,L}(0)^{1/n}=\vol(K\cap L)^{1/n}.
\]
The inequality is strict since the measure has full support on
$K-L$, whereas $g_{K,L}^{1/n}$ cannot be affine there, being
positive in the interior and vanishing on the boundary.

For the plus sign we would like to use the support of $g_{K,-L}$,
which is $K+L$, and at the same time retain the value of $g_{K,L}$
at the origin. It turns out that this can be done at the expense
of replacing $1/n$ by $1/(n+1)$, giving the following strengthening
of the inequality of Milman, Nakamura and Tsuji.

\begin{theorem}\label{thm:conjugate-RS}
Let $n\geq 1$ and let $K,L\subset\R^n$ be convex bodies with
the same centroid. Then
\[
 \frac{\vol(K)\vol(L)}{\vol(K+L)}
 <
 \left(
 \frac{1}{\vol(K)\vol(L)}
 \int_{\R^n}g_{K,-L}(x)^{1+\frac{1}{n+1}}\,dx
 \right)^{n+1}
 < \vol(K\cap L).
\]
Both inequalities are sharp.
\end{theorem}

\begin{proof}
The first inequality follows, as before,  from Jensen's inequality
applied to the strictly convex function $t\mapsto t^{1+1/(n+1)}$,
since $g_{K,-L}$ is nonconstant on $K+L$ and its integral is
$\vol(K)\vol(L)$.
For the second inequality, choose a pair $(u,x-u)$ uniformly in
$K\times L$ and, conditionally on $x$, choose $v$ independently
of $u$ and uniformly in $K\cap(x-L)$. In other words, consider
the probability measure
\[
 d\mu(x,u,v)=
 \frac{dx\,du\,dv}{\vol(K)\vol(L)\,g_{K,-L}(x)}
\]
on the interior of
\[
 D=\{(x,u,v)\in(\R^n)^3:u,v\in K\cap(x-L)\}.
\]
By symmetry, $(v,x-v)$ is also uniformly distributed on $K\times L$.
Thus, setting $z=u+v-x=u-(x-v)$, we have $\mathbb E_\mu z=0$,
since $K$ and $L$ have the same centroid.

The point is that the volume-preserving change of variables
$(x,u,v)\mapsto(z,u,v)$ transforms the condition
$u,v\in K\cap(x-L)$ into $u,v\in K\cap(L+z)$. Thus, for fixed
$z$, the set of pairs $(u,v)$ has volume $g_{K,L}(z)^2$. In
particular, since $\mu$ has positive density in the interior of
$D$, the distribution of $z$ has full support on $K-L$. Moreover,
\[
 \mathbb E_\mu\frac{g_{K,-L}(x)}{g_{K,L}(z)}
 =\frac{1}{\vol(K)\vol(L)}
 \int_{\R^n}g_{K,L}(z)\,dz=1.
\]
Applying H\"older's inequality followed by Jensen's inequality,
we obtain
\[
\begin{aligned}
 \left(\mathbb E_\mu g_{K,-L}(x)^{\frac{1}{n+1}}\right)^{n+1}
 &\leq
 \left(\mathbb E_\mu\frac{g_{K,-L}(x)}{g_{K,L}(z)}\right)
 \left(\mathbb E_\mu g_{K,L}(z)^{1/n}\right)^n\\
 &< g_{K,L}(0)=\vol(K\cap L).
\end{aligned}
\]
The last inequality is strict for the same reason as before.
The left-hand side is precisely the middle term in the statement,
since $x$ has density $g_{K,-L}/(\vol(K)\vol(L))$.

Finally, let $K$ be any convex body with centroid at the origin
and let $L=tK$ with $0<t<1$. Then the rightmost term in the
statement is $(1+t)^n$ times the leftmost one. Letting $t$ tend
to zero proves sharpness of both inequalities.
\end{proof}

In particular, as suggested by Milman, Nakamura and Tsuji in the
remark following \cite[Corollary~1.2]{MNT}, equality is never
attained in the lower bound for either choice of sign.

\end{document}